\documentclass[a4paper]{article}
\usepackage{amsthm,amsfonts,amsmath,amssymb,units}
\usepackage[abbrev,nobysame]{amsrefs}
\usepackage[cp1251]{inputenc}
\usepackage[english]{babel}
\usepackage[final]{graphicx}
\usepackage{setspace}
\usepackage[12pt]{extsizes}
\begin{document}
\newcommand{\per}{{\rm per}}
\newtheorem{teorema}{Theorem}
\newtheorem{lemma}{Lemma}
\newtheorem{utv}{Proposition}
\newtheorem{svoistvo}{Property}
\newtheorem{sled}{Corollary}
\newtheorem{con}{Conjecture}
\newtheorem{zam}{Remark}
\newtheorem{quest}{Question}

\author{Anna A. Taranenko\footnote{Sobolev Institute of Mathematics, Novosibirsk, Russia; \texttt{taa@math.nsc.ru}}}
\title{Minimum and maximum of the permanent of polystochastic matrices of order $3$}
\date{23 December, 2026}
\maketitle

\begin{abstract}
A nonnegative multidimensional  matrix is called polystochastic if the entries in each line sum to $1$. The permanent of a multidimensional matrix is the sum over all diagonals of the products of the entries on each diagonal.   We determine the maximum and minimum of the permanent on the set of $d$-dimensional polystochastic matrices of order $3$. We prove that the maximum is always attained precisely at the $(0,1)$-matrices and for $d\ge 3$ the minimum is attained precisely at the half-sums of two polystochastic $(0,1)$-matrices with disjoint supports. In addition, for polystochastic matrices of arbitrary order $n$ we derive formulas for the permanents over partial diagonals of lengths $2$ and $3$ and show that both quantities depend only on the multiset of entries, not on their arrangement.

 
\end{abstract}

\section{Definitions and preliminaries}

Let $n,d\ge 2$ and put $I_n=\{0,\ldots,n-1\}$. 
A \textit{$d$-dimensional matrix $A$ of order $n$} is a real array
$(a_\alpha)_{\alpha\in I_n^d}$, $a_\alpha\in\mathbb R$, where
$ I_n^d=\{(\alpha_1,\ldots,\alpha_d):\alpha_i\in\{0,\ldots,n-1\}\}$ is the index set. 
For $\alpha,\beta \in I_n^d$, let $\rho(\alpha,\beta)$ be the number of coordinates in which $\alpha$ and $\beta$  differ. 
A \textit{line} is $1$-dimensional submatrix of $A$  obtained by fixing $d-1$ coordinates of indices and letting the remaining one vary over $I_n$. We call the lines  in which the first coordinate varies \textit{rows}.

A matrix $A$ is called a \textit{$(0,1)$-matrix} if all its entries are equal to $0$ or $1$, and $A$ is a \textit{nonnegative} matrix if $a_\alpha\geq0$ for all $\alpha\in I_n^d$. A nonnegative matrix is \textit{polystochastic} if  the entries in each line sum to $1$. The polytope of $d$-dimensional polystochastic matrices of order $n$ is denoted by $\Omega_n^d$.   Two-dimensional polystochastic matrices are known as \textit{doubly stochastic} matrices. A \textit{zero-sum} matrix is a real matrix  in which the entries in every line sum to zero.

For $1\le\ell\le n$, a \textit{partial diagonal of length $\ell$} in $A$ is a set $\{\alpha^1,\ldots,\alpha^\ell\}$ of $\ell$ indices such that $\rho(\alpha^i,\alpha^j)=d$ whenever $i\ne j$.   Denote the set of all such partial diagonals by $D_\ell(A)$, and define $\per_\ell$ to be
$$ \per_\ell A=\sum_{p\in D_\ell(A)}\prod_{\alpha\in p}a_\alpha. $$
Partial diagonals of length $n$ are called \textit{diagonals}. We write $D(A)=D_n(A)$ and define the \textit{permanent} of $A$ by
$$ \per A= \per_n A= \sum_{p\in D(A)}\prod_{\alpha\in p}a_\alpha. $$

Two matrices are called \textit{equivalent} if one can be obtained from the other by permuting the coordinate directions (transposes) and independently permuting the values of each coordinate (permuting the parallel layers of matrices). These operations preserve polystochasticity and the permanents.

Let us define several representatives of the family of polystochastic matrices.
Denote by $J_n^d$ the \textit{uniform} $d$-dimensional matrix of order $n$ all of whose entries are equal to $1/n$. From the definitions, it is clear that  $\per_\ell J_n^d = \frac{n!^{d}}{ \ell!(n-\ell)!^{d}  n^\ell}$  for $1\leq \ell \leq n$. In particular,  $\per J_n^d= \frac{(n!)^{d-1}}{n^n}$. Also, if $A$ is a $d$-dimensional polystochastic matrix of order $n$, then $A - J_n^d$ is a zero-sum matrix. 

Let $\mathcal{M}_n^d$ be the $d$-dimensional $(0,1)$-matrix of order $n$ with entries $m_\alpha=1$ if $\sum\limits_{i=1}^d\alpha_i\equiv0\pmod n$ and $m_\alpha=0$ otherwise, and let $H_n^d$ be the $d$-dimensional matrix of order $n$ with entries $h_\alpha=1/2$ if $\sum\limits_{i=1}^d\alpha_i\equiv0$ or $1\pmod n$ and $h_\alpha=0$ otherwise. It is easy to see that matrices $\mathcal{M}_n^d$  and $H_n^d$ are polystochastic.
It is well known that for every $d$, all $d$-dimensional polystochastic $(0,1)$-matrices of order $3$  are equivalent to the matrix $\mathcal{M}_3^d$, while for $n \geq 4$ there are many other  polystochastic $(0,1)$-matrices of order $n$.

It is easy to see that the permanent of every doubly  stochastics matrix is at most $1$, with equality precisely at permutation matrices.  By the van der Waerden's conjecture, proved independently  by Egorychev~\cite{Eegor.VdWproof} and Falikman~\cite{falikman.VdWproof},  the minimum on $\Omega_n^2$ is $n!/n^n$ and is attained only at the uniform matrix $J_n^2$.

For order $2$, the uniform matrix $J_2^d$ coincides with $H_2^d$. For even $d$, the maximum of the permanent on $\Omega_2^d$ is attained at $\mathcal{M}_2^d$ and the minimum at $J_2^d$. For odd $d$, the maximum is attained at $J_2^d$ and the minimum, which is zero, at $\mathcal{M}_2^d$; see \cite[Example 3]{my.obzor}.

The permanent of every polystochastic matrix of order $3$ is positive by~\cite[Theorem 19]{my.obzor}. Although all $(0,1)$-matrices in $\Omega_3^d$ are equivalent, the number of vertices of this polytope grows doubly exponentially in $d$~\cite{PotTar.polyvertbounds} and each of these vertices can be an extremum for the permanent.   So order $3$ is the first order for which  the question of the extrema of the permanent of polystochastic matrices is non-trivial.

If $n$ is odd or $d$ is even, then $\per H_n^d=2^{1-n}\per \mathcal{M}_n^d$; see the proof of Proposition~4 in~\cite{my.obzor}. The count of transversals in Latin hypercubes of dimension $d-1$ and order $3$ in \cite[Section~6.3]{my.obzor} gives $\per \mathcal{M}_3^d=4\cdot 6^{d-3}-(-3)^{d-3}$ for $d\ge 3$. Consequently,
$$ \per H_3^d=\frac{\per\mathcal{M}_3^d}{4} =6^{d-3}-\frac{1}{4}(-3)^{d-3}.$$

In this paper we show that for polystochastic matrices of order $3$ the maximum is attained at matrices equivalent to the $(0,1)$-matrix $\mathcal{M}_3^d$  and the minimum is achieved  on matrices equivalent to  $H_3^d$.  

\begin{teorema}\label{minper}
Let $A$ be a $d$-dimensional polystochastic matrix of order $3$, where $d\geq3$. Then
$$
\per A \geq  6^{d-3}- \frac1{4} (-3)^{d-3}.
$$
Equality holds if and only if $A$ is equivalent to $H_3^d$.
\end{teorema}

\begin{teorema}\label{maxper}
Let $A$ be a $d$-dimensional polystochastic matrix of order $3$, where $d\geq2$. Then
$$
\per A \leq 4 \cdot6^{d-3}-(-3)^{d-3}.
$$
Equality holds if and only if $A$ is a $(0,1)$-matrix, or equivalently,  if and only if $A$ is equivalent to $\mathcal{M}_3^d$.
\end{teorema}

 The key  to the both proofs is a formula for the $\per_3 A$  in terms of the entries of the zero-sum matrix $B = A -J_n^d$. We also derive a formula for $\per_2 A$. For fixed $n$ and $d$, these quantities depend only on the multiset of entries of $A$ and not on their arrangement. The formulas extend the corresponding results for doubly stochastic matrices; see   \cite{dokovich.vanderWaerden, kopotun.permconj}.

For order $4$, in~\cite{PerPotTarVlad.poly4zero} it was proved that the permanent is positive for even $d$ and it was characterized all polystochastic matrices with zero permanent for odd $d$. The problems of the maximum of the permanent in $\Omega_4^d$ for all $d \geq 3$ and the minimum of the permanent for all even $d \geq 4$ are  open.

\textbf{AI usage disclosure:} The main results of the paper were obtained in interaction with ChatGPT-5 Sol and ChatGPT-6 Astra. The latter model was also used to check the language and exposition of the manuscript.  The author independently verified and rewrote all AI-generated material  and takes full responsibility for all mathematical claims in the paper.

\section{Formulas for $\per_2$ and $\per_3$ of poly\-sto\-chastic matrices}

For a $d$-dimensional polystochastic matrix $A$ of order $n$, let $F(A)$ denote its squared Frobenius norm:
$$ F(A)=\sum_{\alpha\in I_n^d}a_\alpha^2. $$

We first express  $\per_2$ of $A$ in terms of $F(A)$.

\begin{utv} \label{zerolines}
Let $A$ be a $d$-dimensional polystochastic matrix of order $n\ge 2$, and put $B=A-J_n^d$.   Then 
$$\per_2 A =  \per_2 J_n^d +  \frac{1}{2}(-1)^d\bigl(F(A)-n^{d-2}\bigr) $$
and
$$ \per_2 B = \frac{1}{2}  (-1)^d F(B).$$
\end{utv}

\begin{proof}
For each  pair  of indices $\alpha$, $\beta$  with $\rho(\alpha,\beta)=d$, we have
$$a_{\alpha} a_\beta = (1/n +  b_{\alpha}) (1/n +  b_{\beta}) = 1/n^2 + (b_{\alpha} + b_{\beta})/n + b_{\alpha} b_\beta.$$

Summing this equation over all ordered pairs $(\alpha,\beta)$ of such indices  and using that the sum of entries of $B$ over each line is $0$, we get that 
$$ 2 \per_2 A = \frac{1}{n^2} \cdot n^{d}(n-1)^d+ 2\per_2 B =  2\per_2  J_n^d + 2\per_2 B. $$

Also, summing $b_\alpha^2=a_\alpha^2-2a_\alpha/n+1/n^2$ over all $\alpha\in I_n^d$ and using $\sum\limits_{\alpha \in I_n^d} a_\alpha=n^{d-1}$ gives $F(B)=F(A)-n^{d-2}$.

To evaluate $\per_2 B$, fix $\alpha\in I_n^d$. Let $B_\alpha$  be the $d$-dimensional matrix of order $n-1$ composed by entries with indices $\beta$ such that $\rho(\alpha, \beta) = d$ and let $I(B_\alpha) \subseteq I_n^d$ be the index set of $B_\alpha$. Since $B$ is a zero-sum matrix, the induction on $d$ easily implies that
$$\sum\limits_{\beta \in I(B_{\alpha})} b_{\beta} = (-1)^d b_{\alpha}.$$
Multiplying this equation by $b_\alpha$ and summing over all $\alpha\in I_n^d$, we obtain
$$ 2 \per_2 B = \sum_{ \alpha,\beta\in I_n^d, \rho(\alpha, \beta) = d } b_\alpha b_\beta =(-1)^d\sum_{\alpha\in I_n^d}b_\alpha^2 = (-1)^d F(B).$$
Substituting this identity and $F(B)=F(A)-n^{d-2}$ into the expression for $2\per_2 A$ proves the first formula as well.

\end{proof}


We next express $\per_3 A$ in terms of the squared Frobenius norm of $B=A-J_n^d$ and the sum of the cubes of its entries.

\begin{utv}\label{per3general}
Let $A$ be a $d$-dimensional polystochastic matrix of order $n\geq3$, where $d\geq2$, and put $B=A-J_n^d$, so that $b_\alpha=a_\alpha-\frac1n$. Then
$$ \per_3 A= \per_3 J_n^d  +\frac{(-1)^d(n-2)^d}{2n}F(B) +\frac{2^{d-1}}3\sum_{\alpha\in I_n^d}b_\alpha^3 $$
and 
$$\per_3 B =\frac{2^{d-1}}3\sum_{\alpha\in I_n^d}b_\alpha^3 . $$
\end{utv}

\begin{proof}
Let $\mathcal{T}_n^d$ be the set of all ordered partial diagonals of length $3$ in $I_n^d$: $\mathcal{T}_n^d$  consists of triples $ (\alpha,\beta,\gamma)$ such that $\rho(\alpha, \beta) = \rho(\alpha, \gamma) = \rho(\beta, \gamma) = 3$.  The size of $\mathcal{T}_n^d$ is  $(n(n-1)(n-2))^d$   and  each partial diagonal of length $3$ occurs in six different orders in  $\mathcal{T}_n^d$. Therefore,
$$ 6\per_3 A=\sum_{(\alpha,\beta,\gamma) \in \mathcal{T}_n^d}
\left(\frac1n+b_\alpha\right)
\left(\frac1n+b_\beta\right)
\left(\frac1n+b_\gamma\right). $$
Expanding the products and using the symmetry among the three indices, we obtain
\begin{equation}\label{per3expansion}
6\per_3 A = 6 \per_3 J_n^d
+\frac3{n^2}\sum_{(\alpha,\beta,\gamma) \in \mathcal{T}_n^d}b_\alpha 
+\frac3n\sum_{(\alpha,\beta,\gamma) \in \mathcal{T}_n^d} b_\alpha b_\beta
+\sum_{(\alpha,\beta,\gamma) \in \mathcal{T}_n^d} b_\alpha b_\beta b_\gamma.
\end{equation}
We evaluate the three sums separately.

For each fixed  $\alpha$, there are $((n-1)(n-2))^d$ choices of $(\beta,\gamma)$ such that $(\alpha,\beta,\gamma)\in\mathcal{T}_n^d$.  Since the  entries of $B$ sum to zero, we get
$$ \sum_{(\alpha,\beta,\gamma) \in \mathcal{T}_n^d} b_\alpha =((n-1)(n-2))^d\sum_{\alpha\in I_n^d}b_\alpha=0. $$

For each ordered pair $(\alpha,\beta)$ with $\rho(\alpha, \beta) = d$, there are exactly $(n-2)^d$ choices of $\gamma$ completing the triple.  Thus Proposition~\ref{zerolines} gives
$$ \sum_{(\alpha,\beta,\gamma) \in \mathcal{T}_n^d} b_\alpha b_\beta =(n-2)^d
\sum_{\alpha, \beta \in I_n^d: \rho(\alpha, \beta) = d } b_\alpha b_\beta =2(n-2)^d\per_2 B =(-1)^d(n-2)^dF(B).
$$

The last sum is $6 \per_3 B$.  To  evaluate it, consider three real sequences $(u_i)$, $(v_i)$, and $(w_i)$ indexed by $I_n$ and satisfying $ \sum\limits_{i=0}^{n-1}u_i=\sum\limits_{i=0}^{n-1}v_i =\sum\limits_{i=0}^{n-1}w_i=0. $
We claim that
\begin{equation}\label{zerotriple}
 \sum_{r \neq s; r \neq t; s \neq t }u_r v_s w_t =2\sum_{i=0}^{n-1} u_i v_i w_i.
 \end{equation}
Indeed, summing first over $t$  and then using the other two zero-sum conditions gives
\begin{gather*}
\sum_{r \neq s; r \neq t; s \neq t } u_rv_sw_t =\sum_{r\ne s}u_rv_s(-w_r-w_s) =-\sum_r u_rw_r\sum_{s\ne r}v_s -\sum_s v_sw_s\sum_{r\ne s}u_r =  \\
\sum_r u_rv_rw_r+\sum_s u_sv_sw_s
=2\sum_i u_iv_iw_i.
\end{gather*}

Write $\alpha=(r,\alpha')$, $\beta=(s,\beta')$, and $\gamma=(t,\gamma')$. For each fixed $(\alpha',\beta',\gamma')\in\mathcal{T}_n^{d-1}$, apply~\eqref{zerotriple} to the three lines of $B$ obtained by varying the first coordinate. This gives
$$ 6 \per_3 B =  \sum_{(\alpha,\beta,\gamma) \in \mathcal{T}_n^d} b_\alpha b_\beta b_\gamma
=2\sum_{i=0}^{n-1}
\sum_{(\alpha',\beta',\gamma') \in \mathcal{T}_{n}^{d-1}}
b_{i,\alpha'}b_{i,\beta'}b_{i,\gamma'}. $$
Thus we can replace the condition that the first coordinates are pairwise distinct by the condition that they are equal, at the cost of a factor of $2$. Repeat this operation for each remaining coordinate. At every step the coordinates already made equal are held fixed, so each sequence to which~\eqref{zerotriple} is applied is still a line of $B$ and has sum zero. After all $d$ steps, the three indices coincide, and therefore
$$6 \per_3 B =    \sum_{(\alpha,\beta,\gamma) \in \mathcal{T}_n^d} b_\alpha b_\beta b_\gamma
=2^d\sum_{\alpha\in I_n^d}b_\alpha^3. $$

Substituting the three sums  into~\eqref{per3expansion} and dividing by $6$  gives the formula for $\per_3 A$.
\end{proof}

The proofs of the identities for $\per_2 B$ and $\per_3 B$ use only the zero line sums of $B$. Thus both identities hold for every real zero-sum matrix of the corresponding order and dimension.

\section{Proof of the main results}

For the proofs of Theorems~\ref{minper} and~\ref{maxper}, we need additional notation and lemmas.

Given a $d$-dimensional polystochastic matrix $A$ of order $3$, let  $T(A)$ be the sum of the  row products:
$$ T(A)=\sum_{\beta\in I_3^{d-1}}a_{0,\beta}a_{1,\beta}a_{2,\beta}, $$
and let $S(A)$ denote the sum of the pairwise products taken within rows:
$$ S(A)=\sum_{\beta\in I_3^{d-1}} \bigl(a_{0,\beta}a_{1,\beta}+a_{0,\beta}a_{2,\beta}
+a_{1,\beta}a_{2,\beta}\bigr). $$

The next lemma relates $S(A)$ and $T(A)$ to the squared Frobenius norm $F(A)$.

\begin{lemma}\label{relations}
For  every $d$-dimensional polystochastic matrix $A$ of order $3$ the following statements hold:
\begin{enumerate}
\item $ F(A)+2S(A)=3^{d-1};$
\item $ 9T(A)\leq S(A);  $
\item $ 2F(A)\geq3^{d-1}-9T(A). $ Equality holds if and only if every row of $A$ is either $(1/3,1/3,1/3)$ or a permutation of $(1/2,1/2,0)$.
\end{enumerate}

\end{lemma}

\begin{proof}
1.  Let $a,b,c$ be the entries of a row of $A$. Then
$$ a^2+b^2+c^2+2ab+2ac+2bc=(a+b+c)^2=1. $$
Summing this identity over all $3^{d-1}$ rows proves the assertion.

2. For every row of $A$ with entries $a,b,c$, we have
$$ ab+ac+bc-9abc =(a+b+c)(ab+ac+bc)-9abc =a(b-c)^2+b(a-c)^2+c(a-b)^2\geq0. $$
Summing over all rows gives $S(A)-9T(A)\geq0$.

3. The well-known  Schur's inequality of degree $3$ states that  for nonnegative real numbers $a$, $b$, and $c$,
$$ (a+b+c)^3 + 9abc \geq  4(a+b+c)(ab+bc+ac)$$
with equality if and only if $a = b = c$ or two of the numbers are equal and the third is zero.
If, in addition,  $a+b+c=1$, then we get
$$ 1+9abc\geq4(ab+ac+bc) $$
with equality precisely when $(a,b,c)=(1/3,1/3,1/3)$ or $(a,b,c)$ is a permutation of $(1/2,1/2,0)$.

Since $a^2+b^2+c^2=1-2(ab+bc+ac)$,  this   inequality is equivalent to 
$$ 2(a^2+b^2+c^2)\geq1-9abc. $$

Summing over the rows gives $2F(A)\ge 3^{d-1}-9T(A)$. Equality holds if and only if it holds in every row.
\end{proof}

For order $3$, we have $\per A=\per_3 A$. Proposition~\ref{per3general} therefore yields a formula for the permanent in terms of $F(A)$ and $T(A)$.

\begin{lemma}\label{perFN}
For every $d$-dimensional polystochastic matrix $A$ of order $3$ with $d\geq2$,
$$ \per A=\frac{2^{d-1}+(-1)^d}{6}\bigl(F(A)-3^{d-2}\bigr) +2^{d-1}T(A).$$
\end{lemma}

\begin{proof}
By Proposition~\ref{per3general} with $n=3$
$$\per A = \per_3 A  =\frac{6^{d-1}}{27} +\frac{(-1)^d}{6}F(B) +\frac{2^{d-1}}3\sum_{\alpha\in I_3^d}b_\alpha^3, $$
where $B=A-J_3^d$ and $b_{\alpha} = a_{\alpha} - 1/3$. 
For a row $(u,v,w)$ of $B$, we have $u+v+w=0$. Applying~\eqref{zerotriple} to three copies of this row gives 
$$  3uvw = u^3 + v^3 + w^3.$$

 For  the corresponding row $(a,b,c)$ of the polystochastic matrix  $A$, we have
$$ \left(a-\frac13\right)\left(b-\frac13\right) \left(c-\frac13\right)
=abc-\frac{ab+ac+bc}{3}+\frac2{27}, $$
because $a+b+c=1$. 
Multiplying by $3$, summing over the $3^{d-1}$ rows, and using Lemma~\ref{relations}(1), we obtain
$$ \sum_{\alpha\in I_3^d}b_\alpha^3 =3T(A)-S(A)+2\cdot3^{d-3} =3T(A)+\frac12\bigl(F(A)-3^{d-2}\bigr)-3^{d-3}. $$

Substituting this expression and $F(B)=F(A)-3^{d-2}$ into the formula for $\per A$ gives
\begin{gather*} \per A = \frac{6^{d-1}}{27}
+\frac{(-1)^d}{6}\bigl(F(A)-3^{d-2}\bigr) +\frac{2^{d-1}}3
\left(3T(A)+\frac12\bigl(F(A)-3^{d-2}\bigr)-3^{d-3}\right)  = \\ 
\frac{2^{d-1}+(-1)^d}{6}\bigl(F(A)-3^{d-2}\bigr) +2^{d-1}T(A).
\end{gather*}

\end{proof}

Now we are ready to prove the main results of the paper. 

\begin{proof}[Proof of Theorem~\ref{minper}]
By Lemma~\ref{relations}(3), 
$$ F(A)-3^{d-2}\geq\frac{3^{d-2}}2-\frac92T(A). $$

The coefficient of $F(A)$ in Lemma~\ref{perFN} is positive. Substituting the lower bound gives
$$
\per A \geq  6^{d-3}- \frac{1}{4}(-3)^{d-3}
+\frac{2^{d-1}-3(-1)^d}{4}T(A) . $$
Since  $T(A)\geq0$ and $2^{d-1}-3(-1)^d>0$ for $d\geq3$, it follows that
$$ \per A \geq  6^{d-3}- \frac{1}{4}(-3)^{d-3}. $$

Equality holds exactly when $T(A)=0$ and equality holds in Lemma~\ref{relations}(3). Since the row products are nonnegative, $T(A)=0$ means that each row contains a zero. By the equality cases in Lemma~\ref{relations}(3), these two conditions hold precisely when each row of $A$ is a permutation of $(1/2,1/2,0)$. All entries of $A$ then belong to $\{0,1/2\}$. Since every line sums to $1$, every line contains exactly two entries equal to $1/2$.

Next, note that  the matrix $3 J_3^d-2A$ is a polystochastic $(0,1)$-matrix of order $3$ which is always equivalent to the matrix  $\mathcal{M}_3^d$. Consequently, the matrix  $A$ is equivalent to the matrix $ H_3^d.$
\end{proof}

\begin{proof}[Proof of Theorem~\ref{maxper}]
By Lemma~\ref{relations}(1), we have
$$ F(A)-3^{d-2}=2\cdot3^{d-2}-2S(A). $$
Substitution into Lemma~\ref{perFN} gives
$$ \per A=4\cdot6^{d-3}-(-3)^{d-3}
-\frac{2^{d-1}+(-1)^d}{3}S(A)+2^{d-1}T(A). $$
Now apply Lemma~\ref{relations}(2) in the form $T(A)\leq S(A)/9$ to obtain
$$
\per A \leq 4\cdot6^{d-3}-(-3)^{d-3} -\frac{2^d+3(-1)^d}{9}S(A).
$$
Since  $S(A)\geq0$ and $2^d+3(-1)^d>0$ for $d\geq2$, we obtain
$$\per A \leq 4\cdot6^{d-3}-(-3)^{d-3}.$$

Equality holds if and only if $S(A)=0$. Since every summand in $S(A)$ is nonnegative, each row with entries $a,b,c$ satisfies $ab=ac=bc=0$. Together with $a+b+c=1$, this means that each row is a permutation of $(1,0,0)$. Thus $A$ is a polystochastic $(0,1)$-matrix and  every such matrix is equivalent to $\mathcal{M}_3^d$.
\end{proof}

\section*{Acknowledgments}
The work was carried out within the framework of the state contract of the Sobolev Institute of Mathematics (FWNF-2026-0011).

\end{document}